\documentclass[11pt]{amsart}
\usepackage{amsmath,amssymb,amsthm,graphicx}
\usepackage[margin=1in]{geometry}
\usepackage{tikz-cd,enumitem}
\usepackage[hidelinks]{hyperref}

\numberwithin{equation}{section}

\newtheorem{theorem}{Theorem}[section]
\newtheorem{lemma}[theorem]{Lemma}
\newtheorem{corollary}[theorem]{Corollary}
\newtheorem{proposition}[theorem]{Proposition}
\theoremstyle{definition}
\newtheorem{example}[theorem]{Example}
\newtheorem{remark}[theorem]{Remark}
\newtheorem*{revisitedexample}{\hyperref[\revisitedexamplelabel]{Example \ref*{\revisitedexamplelabel} revisited}}
\newenvironment{examplerevisited}[1]
  {\def\revisitedexamplelabel{#1}\begin{revisitedexample}}
  {\end{revisitedexample}}

\newcommand{\wh}{\widehat}
\newcommand{\wt}{\widetilde}
\newcommand{\mc}{\mathcal}
\newcommand{\F}{\mathbb{F}}
\newcommand{\Z}{\mathbb Z}
\newcommand{\Kh}{\mathit{Kh}}
\newcommand{\CKh}{\mathit{CKh}}
\newcommand{\cubeht}{\operatorname{ht}}
\newcommand{\rKh}{\widetilde{\Kh}}
\newcommand{\rank}{\operatorname{rank}}
\newcommand{\im}{\operatorname{im}}
\newcommand{\diag}{\operatorname{diag}}

\title{Khovanov torsion detects the unknot}
\author{Zhechi Cheng}
\address{School of Mathematics and Statistics, Wuhan University, Wuhan, Hubei, 430072, China}
\email{\href{mailto:zcheng@whu.edu.cn}{zcheng@whu.edu.cn}}

\begin{document}

\begin{abstract}
We prove a conjecture of Shumakovitch that the integral Khovanov homology of every nontrivial knot contains a $\mathbb{Z}/2\mathbb{Z}$-summand. We also show that the reduced Bar-Natan homology over $\mathbb{F}_2[h]$ contains a $\mathbb{F}_2[h]/(h)$-summand. As a consequence, a knot is the unknot if and only if its reduced Khovanov homology is supported in a single quantum grading modulo four.
\end{abstract}
\maketitle
\setcounter{tocdepth}{1}
\tableofcontents

\section{Introduction}\label{intro}

Shumakovitch \cite[Conjecture 1]{Shu14} conjectured that every nontrivial knot has $2$-torsion in its integral Khovanov homology. He proved the alternating case \cite[Corollary 5]{Shu14}. Gujral and Wang \cite[Corollary 2]{GW25} proved the conjecture for knots of unknotting number one. The author proved the conjecture for semi-adequate knots \cite[Theorem 1.8]{Cheng26}, based on the earlier work of Przytycki and Sazdanovi{\'c} \cite{PS14}.

Throughout the paper, we use $\Kh^{i,j}$ and $\rKh^{i,j}$ for unreduced and reduced even Khovanov homology \cite{K00,K03}. A homogeneous element $x$ of bidegree $(i,j)$ has homological grading $i$ and quantum grading $q(x)=j$. Unless otherwise specified, we take coefficients in $\F=\F_2$ and omit them from the notation.

\begin{theorem}\label{main}
Let $K$ be a nontrivial knot in $S^3$. Then $\Kh(K;\Z)$ contains a $\Z/2\Z$-summand.
\end{theorem}

\noindent Kronheimer and Mrowka \cite[Theorem 1.1]{KMunknot} proved that (reduced) Khovanov homology detects the unknot. Since $\Kh(U;\Z)$ is torsion-free, Theorem \ref{main} gives an alternative proof of Khovanov unknot detection \cite[Problem 1.30]{BKR26}.

We now explain how do we detect a $\Z/2\Z$-summand in $\Kh(K;\Z)$ using reduced Khovanov homology over $\F$. Turner \cite[Section 3.3]{Turner06} defined a map $b$ on reduced Khovanov homology and identified it with the first differential in the reduced Bar-Natan spectral sequence over $\F$. On unreduced Khovanov homology, Shumakovitch \cite[Lemma 3.2.A]{Shu21} expressed the corresponding differential as a commutator with the mod $2$ Bockstein homomorphism. We show that if $b\ne0$, then the first Bockstein homomorphism on $\Kh(K)$ is nonzero. Thus it suffices to prove that $b\ne0$ for every nontrivial knot.

\begin{theorem}\label{bnsummand}
For every nontrivial knot $K$, the reduced Bar-Natan homology of $K$ over $\F[h]$ has a direct summand isomorphic to $\F[h]/(h)$ up to a grading shift. More generally, for any knot $K$, we have $b=0$ if and only if no such direct summand occurs.
\end{theorem}

\noindent Theorem \ref{main} follows from Theorem \ref{bnsummand} and Lemma \ref{bock}. We can also use $b$ to detect the unknot. For any nontrivial knot $K$, there is a homogeneous class $x\in\rKh(K)$ with $b(x)\ne0$, and the quantum gradings of $x$ and $b(x)$ differ by two.

\begin{corollary}\label{modfour}
A knot $K$ is the unknot if and only if $\rKh(K;\F)$ is supported in a single quantum grading modulo four. The same holds with integral coefficients.
\end{corollary}

In \cite[Section 5.1]{Cheng26}, the author computed $\Kh^2(L;\Z)$ for fibered positive links $L$. A key ingredient was that Lee's differentials preserve the quantum grading modulo four. In the current paper, we use the quantum grading modulo four to study $b$. Since $b$ raises the quantum grading by two, if $\rKh(K)$ is supported in a single quantum grading modulo four, we must have $b=0$. 

In Section \ref{reduction} we use Proposition \ref{operator} to show the converse that if $b=0$, then $\rKh(K)$ is supported in quantum gradings divisible by four. Nahm's spectral sequence \cite[Theorem 1.2]{Nahm25b} for the mirror $\overline K$ would then imply that $\wh{HFK}(\overline K)$ is supported in Alexander gradings of the same parity. However Ozsv\'ath and Szab\'o \cite{OSgenus} and Wang \cite[Theorem 1.1]{WangTop} give nonvanishing in Alexander gradings $g$ and $g-1$, respectively, for a knot of genus $g>0$. Thus $b\ne0$ for every nontrivial knot.

\subsection*{Acknowledgements}
The author thanks Zhenkun Li and Robert Lipshitz for helpful mathematical discussions. The author is partially supported by NSFC grant No. 12401087.

The first two sections were mostly written by the author, modulo some language edits from ChatGPT. ChatGPT proposed Proposition \ref{operator} and the argument used to prove it in Sections \ref{cube} and \ref{operators}. After checking the argument line by line, the author substantially revised and expanded the exposition to make the proof easier to follow. ChatGPT also helped prepare the figures.

\section{Reduction to a conjugation formula}\label{reduction}

We use the mod $2$ Bockstein homomorphism to reduce the existence of a $\Z/2\Z$-summand in $\Kh(K;\Z)$ to the nonvanishing of $b$ on $\rKh(K;\F)$. We then reduce Theorems \ref{main} and \ref{bnsummand} to the conjugation formula in Proposition \ref{operator}.

\subsection{The Bar-Natan differential and the Bockstein}
Fix a diagram of $K$ with a marked point. We write $\CKh_h(K)$ for the reduced Bar-Natan complex over $\Z[h]$, with $\deg h=(0,-2)$. The Bar-Natan deformation \cite[Section 9.3]{BN05}, \cite[Section 2.1]{DLS26} uses the Frobenius algebra $\Z[h,X]/(X^2-hX)$ with comultiplication
\[
 \Delta(1)=1\otimes X+X\otimes1-h(1\otimes1),\qquad
 \Delta(X)=X\otimes X .
\]
Here $\{a\}$ denotes an upward shift in the quantum grading by $a$. To obtain the reduced complex, we set the variable for the marked circle equal to zero. We also shift the quantum grading by $-1$ so that $\rKh(U)\cong\F(0,0)$ for the unknot $U$. Let
\[
 R=\F[h]/(h^2),\qquad C_R=\CKh_h(K)\otimes_{\Z[h]}R,\qquad C_0=C_R/hC_R .
\]
Then $H(C_0)=\rKh(K;\F)$. In the square-free dot basis, $C_R$ has differential $\partial_0+h\partial_1$. The short exact sequence
\begin{equation}\label{coeffseq}
 0\longrightarrow C_0\{-2\}\xrightarrow{\ h\ } C_R
       \longrightarrow C_0\longrightarrow 0
\end{equation}
has connecting homomorphism $b\colon[z]\mapsto[\partial_1 z]$ of bidegree $(1,2)$ after suppressing the shift.

Thus $b$ is the obstruction to lifting a class to $H(C_R)$. To lift $z$ to a cycle $z+hz_1$, we need to solve $\partial_0 z_1=\partial_1 z$. This is possible if and only if $b([z])=0$.

\begin{lemma}\label{bock}
If the connecting homomorphism $b$ is nonzero, then $\Kh(K;\Z)$ has a $\Z/2$ summand.
\end{lemma}

\begin{proof}
We write $C=\CKh(K;\Z)$ for the unreduced Khovanov complex and $T$ for the dot on the marked circle. In the integral reduction sequence
\[
 0\longrightarrow (C/TC)\{-2\}\xrightarrow{\ \cdot T\ } C
   \xrightarrow{\ T=0\ } C/TC\longrightarrow0,
\]
the first map sends the class of $z$ to $Tz$. This is well-defined since $T^2=0$. Compare this with the map from $C_0$ to $C_R$ in Equation \ref{coeffseq}. Up to a grading shift, $C$ is the specialization of the reduced Bar-Natan complex at $h=-2T$.

Write the differential of $\CKh_h(K)$ modulo $h^2$ as $\wt\partial_0+h\wt\partial_1$, where $\wt\partial_i$ reduces to $\partial_i$ modulo two. We use the change of coefficients in \cite[Corollary 2.18]{ILM25} for the tangle obtained by cutting $K$ at the marked point. Here $G=-h$ acts by $2T$. In applying this formula one should take $X-T$ for the dot on each unmarked circle, where $X$ denotes the usual dot on that circle. In fact, $(X-T)^2=-2T(X-T)$ and the new marked dot is zero. Now use square-free monomials in these dots. With respect to $1,T$ for $C$ and $1,h$ for $C_R$, the differentials are given by
\[
\partial_{\Z}=\begin{pmatrix}\wt\partial_0&0\\ -2\wt\partial_1&\wt\partial_0\end{pmatrix},\qquad \partial_R=\begin{pmatrix}\partial_0&0\\ \partial_1&\partial_0\end{pmatrix}.
\]
Recall that the Bockstein homomorphism $\beta$ on $\Kh(K;\F)$ is just the connecting homomorphism for $0\to\Z/2\Z\xrightarrow{\times2}\Z/4\Z\to\Z/2\Z\to0$. In our case $C/2C\cong C_0\{1\}\oplus C_0\{-1\}$. We compute $\beta$ on the first summand. Let $x\in\rKh(K;\F)$ be a class with $b(x)\ne0$. Lifting a representative of $x$ to an integral chain $z$, we get
\[
 w=\frac{\partial_{\Z}(z,0)}{2}
     =\left(\frac{\wt\partial_0 z}{2},-\wt\partial_1 z\right).
\]
Since $\wt\partial_0z$ is divisible by two, $w$ is an integral chain. It is a cycle as $2\partial_\Z w=0$ and the chain groups are free. Its class modulo two, namely $\beta(x,0)$, has second component $b(x)$.

It remains to check the direct summand assertion. We know that $2[w]=0$ in $\Kh(K;\Z)$. Take a basis of $\rKh(K;\F)$ containing $b(x)$. Reduce modulo two, project to the second summand and take the coefficient of $b(x)$. This defines a homomorphism $\Kh(K;\Z)\to\Z/2\Z$ taking $[w]$ to $1$.
\end{proof}

\begin{remark}
In \cite[Section 5.1]{Cheng26}, the author used the reduction exact sequence to compute $\Kh^2(L;\Z)$ for fibered positive links. As in the proof of Lemma \ref{bock}, the connecting homomorphism in this sequence is induced by $-2\wt\partial_1$. Over a field of characteristic two, it vanishes. In computing the first Bockstein homomorphism, we divide $-2\wt\partial_1$ by two before reducing modulo two and obtain $b$.

Over a field of characteristic different from two, the connecting homomorphism is $-2$ times the first reduced Bar-Natan differential. In particular, its rank over $\mathbb Q$ counts the $\mathbb Q[h]/(h)$-summands in reduced Bar-Natan homology. Among the two-term complexes $\mathbb Q[h]\xrightarrow{h^m}\mathbb Q[h]$ only those with $m=1$ contribute to this differential. Kotelskiy, Watson and Zibrowius \cite[Question 9.4]{KWZ19} asked whether every nontrivial knot has such a summand, or equivalently, whether the connecting homomorphism is nonzero over $\mathbb Q$.
\end{remark}

\subsection{The quantum grading modulo four}
The quantum grading is always even on $\rKh(K)$ and $H(C_R)$. For a homogeneous element $v$ of either group, put
\[
 \varepsilon_q(v)=
 \begin{cases}
  0 & \text{if }q(v)\equiv 0\pmod4,\\
  v & \text{if }q(v)\equiv 2\pmod4
 \end{cases}
\]
and extend by linearity over $\F$. On $H(C_R)$ multiplying by $h$ lowers $q$ by two, so $\varepsilon_q$ need not commute with $h$. The map we need is $h\varepsilon_q$. It is $R$-linear, since $\varepsilon_q$ preserves $hH(C_R)$ and
\[
 h\varepsilon_q(hv)=0=h\big(h\varepsilon_q(v)\big)
\]
by $h^2=0$.

We want to show that $b=0$ implies that $\rKh(K)$ is supported in quantum gradings divisible by four. The idea is to find a nilpotent endomorphism $\alpha$ of $\rKh(K)$ preserving $q$ modulo four such that $\alpha+\varepsilon_q$ is conjugate to $\alpha$. Take $m$ such that $\alpha^m=0$. Then $\alpha+\varepsilon_q$ is also nilpotent. On the summand with $q\equiv2\pmod4$ it is invertible since
\[
 (\alpha+\varepsilon_q)(1+\alpha+\cdots+\alpha^{m-1})=1+\alpha^m=1.
\]
Hence this summand vanishes.

We will obtain $\alpha$ from the following identity on $H(C_R)$, which holds for every knot.

\begin{proposition}\label{operator}
There exist an $R$-linear differential $d$ of bidegree $(3,6)$ on $H(C_R)$ and an $R$-linear automorphism $\mathcal{E}$ of $H(C_R)$ such that
\begin{equation}\label{identity}
                    \mathcal{E}^{-1}d\mathcal{E}=d+h\varepsilon_q.
\end{equation}
\end{proposition}
\noindent We will prove this proposition in Sections \ref{cube} and \ref{operators}. We first give an example.
\begin{example}\label{ex:trefoil}
Consider the right-hand trefoil in Figure \ref{trefoil-cube}. We use $U$ for the dot on the unmarked circle at $000$ and $X,Y$ for the two dots at $111$.

\begin{figure}[htbp]
\centering
\includegraphics[width=\linewidth]{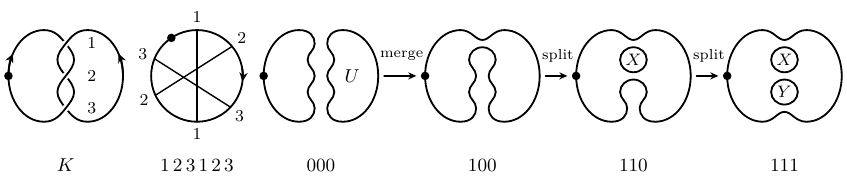}
\caption{The right-hand trefoil, its chord diagram (which we will use in later sections) and a path in the cube of resolutions. The black dots mark the basepoint. The letters label the unmarked circles.}\label{trefoil-cube}
\end{figure}

After cancelling the isomorphisms in the cube, we have
\begin{equation}\label{trefoil-complex}
 C_R\simeq Ru\ \oplus\ \bigl(Ra\xrightarrow{\ h\ }Rv\bigr),
 \qquad |u|=(0,2),\quad |a|=(2,6),\quad |v|=(3,8).
\end{equation}

At $000$ the three merges kill $U$ and send $1$ to the sum of the three units at height one. At each vertex of height two, write $Z$ for the dot on the unmarked circle. The image from height one is spanned by the pairwise sums of the three elements $Z+h$, since each unit maps to the sum of two of them. Thus one copy of $Z+h$ remains. It maps to $(X+h)(Y+h)$ at $111$, so we cancel this pair as well.

We are left with $u=U$ and the three units at $011$, $110$ and $101$ mapping to $X+h$, $Y+h$ and $X+Y+h$, respectively. Take the sum $a$ of these units in place of the third one. Its image is $hv$, where $v=1$ at $111$. Cancelling the first two units against their images gives Equation \ref{trefoil-complex}.

Write a bar for reduction modulo $h$. Now $\partial a=hv$ gives $b([\bar a])=[\bar v]\ne0$. Over $R$, $ha$ is a cycle since $h^2=0$. Thus
\[
 H(C_R)=Ru\oplus\F v\oplus\F w,\qquad w=[ha].
\]
Here $hv=hw=0$. Since $u$ generates the free summand and $q(u)=2$, we have $h\varepsilon_q(u)=hu\ne0$. It follows from Equation \ref{identity} that $d\ne0$. The bidegree of $d$ leaves only one possibility, namely $du=v$. If we let $\mathcal{E}$ fix $u$, then it also fixes $hu$ by $R$-linearity. Evaluating Equation \ref{identity} on $u$ and applying $\mathcal{E}$ gives $v=\mathcal{E}(v+hu)=\mathcal{E}v+hu$. We take
\begin{equation}\label{trefoil-maps}
  du=v,\quad dv=dw=0,\qquad
  \mathcal{E} v=v+hu,\quad \mathcal{E} u=u,\quad \mathcal{E} w=w .
\end{equation}
Since $hv=h^2u=0$, $\mathcal{E}$ is an $R$-linear involution. We get
\begin{equation}\label{trefoil-identity}
 \mathcal{E}^{-1}d\mathcal{E}(u)=\mathcal{E}^{-1}v=v+hu=(d+h\varepsilon_q)(u).
\end{equation}
On $v$ and $w$ both sides are zero. We will see in Section \ref{operators} how these maps arise from the trefoil diagram.
\end{example}

We will use the following two knot Floer homology results to rule out $\varepsilon_q=0$ for nontrivial knots.

\begin{proposition}[{\cite[Theorem 1.1]{Nahm25b}}]\label{nahm-parity}
For a knot $K\subset S^3$, let $\overline K$ be its mirror. There is a spectral sequence over $\F$
\[
 E_2=\rKh(K)\ \Longrightarrow\ \wh{HFK}(\overline K).
\]
The relative grading $q/2$ modulo two on $E_2$ descends to the relative Alexander grading modulo two on $\wh{HFK}(\overline K)$ \cite[Corollary 11.17]{Nahm25b}.
\end{proposition}

\noindent We take $\overline K$ in Nahm's theorem so that the $E_2$ page is $\rKh(K)$. We identify the target as in \cite[Remark 11.18]{Nahm25b}. For a disk $D$ connecting a generator $\mathbf{x}$ to $\mathbf{y}$, we have from \cite[Section 2.5]{Nahm25b} and \cite[Lemma 2.5]{OSknot} that the total basepoint multiplicity $P(D)$ gives the relative Alexander grading modulo two. In terms of the usual Alexander grading $A$,
\[
  P(D)=n_z(D)+n_w(D)=n_z(D)-n_w(D)=A(\mathbf{x})-A(\mathbf{y})\pmod 2.
\]

\begin{proposition}[{\cite{OSgenus}, \cite[Theorem 1.1]{WangTop}}]\label{wang-top}
Let $K\subset S^3$ be a knot of genus $g>0$. Then we must have
\[
 \wh{HFK}(K,g)\ne0 \qquad\text{and}\qquad \wh{HFK}(K,g-1)\ne0.
\]
\end{proposition}

\begin{proof}[Proof of Theorems \ref{main} and \ref{bnsummand} assuming Proposition \ref{operator}] We first show that $hd=0$. Let $v\in H(C_R)$ be homogeneous. Since $d$ has bidegree $(3,6)$, we have
\[
\begin{aligned}
 q(v)\equiv0\pmod4 &\ \Longrightarrow\ d\varepsilon_q(v)=0,\quad\varepsilon_q(dv)=dv,\\
 q(v)\equiv2\pmod4 &\ \Longrightarrow\ d\varepsilon_q(v)=dv,\quad\varepsilon_q(dv)=0.
\end{aligned}
\]
Hence $d\varepsilon_q+\varepsilon_q d=d$ on $H(C_R)$. Since $h^2=0$ we have $(h\varepsilon_q)^2=0$. Squaring Equation \ref{identity}, we see that $hd=0$.

Suppose we have the connecting homomorphism $b=0$. The long exact sequence associated to Equation \ref{coeffseq} gives a short exact sequence
\[
 0\longrightarrow \rKh(K)\{-2\}\xrightarrow{\iota}
 H(C_R)\xrightarrow{\pi}\rKh(K)\longrightarrow 0.
\]
Here $\iota\pi$ is multiplication by $h$. Using exactness and $hd=dh=0$ we get
\[
  \ker h=\ker\pi=\im\iota=\im h,\qquad
  \im d\subseteq\ker h=\im\iota,\qquad
  d(\im\iota)=d(\im h)=0.
\]
It follows that there is a map $\alpha$ on $\rKh(K)$ such that $d=\iota \alpha\pi$. Since $\iota$ lowers the quantum grading by two when we ignore the shift, $\alpha$ has bidegree $(3,8)$.

Let $e$ be the automorphism induced by $\mathcal{E}$ modulo $h$. We have $\pi\mathcal{E}=e\pi$ and $\mathcal{E}\iota=\iota e$, the latter since $\mathcal{E}\iota\pi=\mathcal{E} h=h\mathcal{E}=\iota e\pi$. Using $h\varepsilon_q=\iota\varepsilon_q\pi$, Equation \ref{identity} gives
\[
                   e^{-1}\alpha e=\alpha+\varepsilon_q .
\]
The homological grading on $\rKh(K)$ is bounded. Since $\alpha$ raises it by three, $\alpha$ is nilpotent. Also, $\alpha$ raises $q$ by eight and hence preserves $q$ modulo four. The argument before Proposition \ref{operator} implies that $\varepsilon_q=0$.

It follows that $q/2$ is even on $E_2=\rKh(K)$ in Proposition \ref{nahm-parity}. Hence any two Alexander gradings $s,t$ with
\[
 \wh{HFK}(\overline K,s)\ne0 \qquad\text{and}\qquad \wh{HFK}(\overline K,t)\ne0
\]
satisfy $s\equiv t\pmod2$. If $K$ is nontrivial, we may take $s=g(\overline K)$ and $t=s-1$ by Proposition \ref{wang-top}, a contradiction. Thus $b\ne0$, and Theorem \ref{main} follows from Lemma \ref{bock}.

We return to Theorem \ref{bnsummand}. Let $K$ be any knot and put $C_h=\CKh_h(K)\otimes_{\Z[h]}\F[h]$. We look for a class in $H(C_h)$ which is killed by $h$ and is not a multiple of $h$. For example, in $\F[h]/(h^2)$ the class of $h$ generates a copy of $\F[h]/(h)$ which is not a direct summand.

Recall that $C_0=C_h/hC_h$ and $C_R=C_h/h^2C_h$. Denote the projection from $C_h$ to $C_0$ by $p$. We have the following commutative diagram of short exact sequences.
\[
\begin{tikzcd}[column sep=2em]
0\arrow[r] & C_h\{-2\}\arrow[r,"h"]\arrow[d,"p"'] & C_h\arrow[r,"p"]\arrow[d] & C_0\arrow[r]\arrow[d,equal] & 0\\
0\arrow[r] & C_0\{-2\}\arrow[r,"h"] & C_R\arrow[r] & C_0\arrow[r] & 0.
\end{tikzcd}
\]
The top row is exact since $C_h$ is free over $\F[h]$ in each degree. On $C_R$ the kernel of multiplication by $h$ is $hC_R$. In the bottom row, the map labeled $h$ sends $p(v)$ to $hv\bmod h^2$. Its image is $hC_R$ and it is injective since $hv\in h^2C_h$ implies $v\in hC_h$. The middle vertical map is reduction modulo $h^2$.

Write $\delta$ for the connecting map of the top row and recall that the one for the bottom row is $b$. A cycle $z\in C_0$ lifts to some $\widetilde z\in C_h$ with $\partial\widetilde z=hw$. Note that $\partial w=0$ since $h\partial w=0$. We use $\widetilde z\bmod h^2$ as a lift of $z$ in Equation \ref{coeffseq} and get
    \[
     \delta([z])=[w],\qquad b([z])=[p(w)]=p_*\delta([z]).
    \]
By the long exact sequence of the top row, we have
\[
 \im b=p_*(\im\delta)=p_*(\ker h),\qquad \ker p_*=hH(C_h).
\]
It follows that $b\ne0$ if and only if some homogeneous $y\in H(C_h)$ is killed by $h$ but is not in $hH(C_h)$. A generator of an $\F[h]/(h)$ direct summand is such an element.

We have to check that the copy of $\F[h]/(h)$ generated by such a $y$ splits off. By exactness $p_*y\ne0$. Let $f\colon H(C_0)\to\F$ be a homogeneous linear functional taking $p_*y$ to $1$. Then $fp_*$ takes $y$ to $1$ and is zero on $hH(C_h)$. Thus $fp_*$ is an $\F[h]$-linear left inverse to $1\mapsto y$, where we identify $\F$ with $\F[h]/(h)$ and shift the grading by the bidegree of $y$.
\end{proof}

\begin{proof}[Proof of Corollary \ref{modfour}]
The only if part obviously holds. Now suppose $K$ is nontrivial. By Theorem \ref{bnsummand}, there is some $j$ such that $b$ is nonzero from quantum grading $j$ to quantum grading $j+2$. Both $\rKh^{*,j}(K)$ and $\rKh^{*,j+2}(K)$ are nonzero. By the universal coefficient theorem, one can easily deduce that the same is true with $\Z$ coefficients.
\end{proof}

\section{A spectral sequence from the cube of resolutions}\label{cube}

We return to Proposition \ref{operator}. In this section we will construct $d$. Following Ballinger \cite[Section 3]{Bal20}, associate a polynomial ring to each vertex of the cube of resolutions and consider the direct sum of these rings. We put a differential $Q$ on each summand. The maps along the edges of the cube give another differential $D$.

Filter the resulting complex with differential $\mathcal{D}=Q+D$ by height. We will see that taking homology at each vertex recovers the module associated to the circles in the resolution, and that $D$ induces the usual saddle maps. In other words, we will prove in Proposition \ref{firstpage} that
\[
  (E_1,d_1)\cong C_R,\qquad E_2=E_3\cong H(C_R).
\]
Since $d_2=0$ for grading reasons and $d_3$ is $R$-linear of bidegree $(3,6)$, we take $d=d_3$ in Proposition \ref{operator}. We will not need the later pages.

\subsection{The two differentials \texorpdfstring{$Q$ and $D$}{Q and D}}
Suppose our diagram has $n>0$ crossings, numbered from $1$ to $n$. Starting at the marked point, go once around the oriented knot. We obtain a word of length $2n$ by recording the crossings in the order we meet them.

We say $i$ and $j$ are interlaced if they occur in the order $i,j,i,j$ or $j,i,j,i$. Put $A_{ij}=1$ for such a pair and $A_{ij}=0$ otherwise, including $i=j$. We view $A$ as a matrix over $\F$. The matrix $A$ is the adjacency matrix of the intersection graph of the chord diagram.

The matrix $A$ is symmetric with zero diagonal. In addition,
\[
   A\mathbf{1}=0,
\]
where $\mathbf{1}$ has all its entries equal to one. To see this at $i$, take the oriented smoothing of that crossing. It separates the two intervals between the visits to $i$ into two closed curves. The two curves intersect at precisely the crossings interlaced with $i$. Their mod two intersection number in the plane is zero.

Let $\nu$ denote the oriented resolution. Thus $\nu_i=0$ at a positive crossing and $\nu_i=1$ at a negative crossing. For a vertex $\sigma\in\{0,1\}^n$, put
\[
\begin{aligned}
  s&=|\sigma|, & \cubeht(\sigma)&=s-|\nu|, \\
  \tau_i&=\sigma_i+\nu_i, & T_\sigma&=A+\diag(\tau).
\end{aligned}
\]
Here $|\cdot|$ counts the ones. We call $\cubeht(\sigma)$ the height of $\sigma$. We have $\tau_i=1$ just when the smoothing at $i$ differs from the oriented one.

\begin{examplerevisited}{ex:trefoil}
We read $1,2,3,1,2,3$ in Figure \ref{trefoil-cube}. All pairs interlace and $\nu=0$, so
\begin{equation}\label{trefoil-matrix}
 T_\sigma=\begin{pmatrix}
 \sigma_1&1&1\\
 1&\sigma_2&1\\
 1&1&\sigma_3
 \end{pmatrix}.
\end{equation}
At $000,100,110,111$ the nullities are $1,0,1,2$, precisely the numbers of unmarked circles in Figure \ref{trefoil-cube}. We explain this in Section \ref{circle-labels}.
\end{examplerevisited}

At every vertex we take a copy of $R[c_1,\ldots,c_n]$. Give $c_i$ weight one and $h$ weight two, and denote the weight by $p$. Put
\[
x_i=c_i^2,\qquad y_i=x_i+h,\qquad
  \theta_i=(Ax)_i=\sum_{j\text{ interlaced with }i}x_j.
\]
In Section \ref{circle-labels} we use the variables $y_i$ to label the circles. For now we just need to consider two operators at each vertex $\sigma$.
\[
  p_i=\partial_{c_i},\qquad \omega_i=c_i p_i+\tau_i.
\]
On a monomial, $c_ip_i$ is the exponent of $c_i$ taken modulo two. Thus $\omega_i$ records whether this exponent and $\tau_i$ have different parities. Changing $\sigma_i$ has the same effect on this parity as multiplying by $c_i$. If we do both, the parity stays the same.

Along an edge in direction $i$, let $E_i$ be the identity from the copy with $\sigma_i=0$ to the one with $\sigma_i=1$, and let $F_i$ be the identity in the reverse direction. On all other summands these maps are zero. We use $[f,g]=fg+gf$ over $\F$. Define
\[
\begin{aligned}
  D&=\sum_i c_i\,E_i, & Q&=\sum_i c_i(\theta_i+y_i\,\omega_i), \\
  \mathcal{D}&=Q+D, & H_i&=c_i\,F_i .
\end{aligned}
\]

In the following formulas $x_i$ denotes multiplication by $c_i^2$.
\begin{enumerate}[leftmargin=*,label=(C-\arabic*),ref=C-\arabic*]
\item\label{cube-differentials} $Q^2=D^2=0$ and $[Q,D]=0$.
\item\label{cube-homotopies} $[Q,H_i]=0$ and $[D,H_i]=x_i$ for each $i$.
\item\label{cube-reverse} $F_i^2=H_i^2=0$ for each $i$, and all the $F_i$, $H_i$ and $x_i$ commute.
\end{enumerate}

For \ref{cube-differentials}, first of all $D^2=0$ since the $E_i$ commute and square to zero. Changing $\sigma_i$ and multiplying by $c_i$ at the same time leaves the eigenvalue of every $\omega_j$ unchanged. This gives
\[
    [\omega_j,c_i\,E_i]=[\omega_j,c_i\,F_i]=0
    \qquad\text{for all }i,j.
\]
In particular, $[Q,D]=0$.

It remains to check $Q^2=0$. Denote the $i$-th summand by $Q_i$. Consider first the terms involving two different summands. They add up to zero as $\omega_i$ commutes with $c_j$ for $i\ne j$ and with $x_j$ for all $j$. For the square of $Q_i$, recall that the value of $\omega_i$ on a monomial changes when we multiply by $c_i$. Thus we always use the two factors $c_i\theta_i$ and $c_i(\theta_i+y_i)$ in computing the square. It follows that
\[
 Q^2=\sum_i x_i\theta_i(\theta_i+y_i)=\sum_{i,j}A_{ij}x_ix_j(x_i+x_j+h)=0.
\]
For the middle equality we used $\theta_i^2=\sum_j A_{ij}x_j^2$, and for the last equality each interlaced pair is counted twice.

For \ref{cube-homotopies} we have $[Q,H_i]=0$ by the same computation with $F_i$ in place of $E_i$. Also $E_j$ commutes with $F_i$ unless $j=i$. In the latter case $E_iF_i$ and $F_iE_i$ are the projections onto the two faces $\sigma_i=1$ and $\sigma_i=0$, respectively. Hence
\[
  [D,H_i] = c_i^2(E_i\,F_i+F_i\,E_i) = x_i.
\]

Finally, \ref{cube-reverse} follows from $H_i=c_iF_i$, as the $F_i$ commute with each other and with the action of the polynomial ring, and $F_i^2=0$.

The map $H_i$ will induce on $H(Q)$ the reverse saddle at $i$, which Sano uses as a dot-sliding homotopy \cite[Section 4.2.2]{SanoYK}.

We filter by height, i.e., we keep all the vertices of height at least $k$ in the $k$-th subcomplex. This is a finite filtration. One can give the whole complex a grading by $p+2\cubeht(\sigma)$, since $Q$ and $D$ both raise it by three. Here we take the direct sum over the three residue classes modulo three. Since $D$ raises the height, only $Q$ survives on the associated graded complex. Thus $E_1=H(Q)$ and $d_1$ is induced by $D$. We use $D$ also for the induced map. Since $h$ acts by a filtered chain map, all differentials in the spectral sequence are $R$-linear.

\subsection{The homology of a vertex}
At a vertex $\sigma$ put $l=T_\sigma y$ and $r=\rank T_\sigma$, regarding $x$ and $y$ as column vectors. Before we compute the homology at an arbitrary vertex, consider a diagram with just one crossing. In the basis $1,c$ over $R[y]$ the differential is given by
\[
   \begin{array}{c|cc}
       & Q(1) & Q(c)\\ \hline
       \tau_1=0 & 0 & y^2+h y\\
       \tau_1=1 & c y & 0
   \end{array}
\]
In the first row the homology is generated by $1$ with the single relation $y^2=h y$. In the second it is generated by $c$ with the relation $y=0$. In particular the generator has weight zero or one according to the rank of $T_\sigma$.

Since $Q$ preserves each vertex, $H(Q)$ splits as a direct sum over the cube. We write $H(Q)_\sigma$ for the summand at $\sigma$ and identify it with the homology of $R[c_1,\ldots,c_n]$ with differential $Q$ at that vertex.

\begin{lemma}\label{vertical}
As a graded $R[y_1,\ldots,y_n]$-module, the homology at $\sigma$ is
\begin{equation}\label{vert}
        H(Q)_\sigma=
 \frac{R[y_1,\ldots,y_n]}{(l_i,\ y_i(y_i+h):1\le i\le n)}\,v_\sigma,
 \qquad p(v_\sigma)=r .
\end{equation}
It is free of rank $2^{n-r}$ over $R$.
\end{lemma}

\begin{proof}
As $c_i^2=y_i+h$, we have a basis over $\mc P=R[y_1,\ldots,y_n]$ consisting of square-free monomials in the $c_i$. Write this as an isomorphism of $\mc P$-modules
\[
 R[c_1,\ldots,c_n]\cong\mc P\otimes_{\F}\bigwedge\nolimits^*\F^n,\qquad
 c_{i_1}\cdots c_{i_s}\longleftrightarrow e_{i_1}\wedge\cdots\wedge e_{i_s},
 \quad i_1<\cdots<i_s,
\]
where $e_i$ denotes the $i$-th standard basis vector and has weight one.

In this basis, the answer depends on whether $c_i$ occurs in a monomial. If it does not, the $i$-th summand in $Q$ inserts $c_i$ with coefficient $\theta_i+\tau_i y_i=l_i$. Here we used $A\mathbf{1}=0$. If $c_i$ already occurs, multiplying by $c_i$ gives $x_i$ and the coefficient is $x_i(l_i+y_i)$. The terms which insert $c_i$ give exterior multiplication by $l$. The remaining terms in $Q$ give contraction with the linear form
\[
 e_i\longmapsto x_i(l_i+y_i).
\]

\smallskip
\noindent\emph{Eliminating one generator.} In any basis of $\F^n$, pick a basis vector $e$ and write an element in the form $a+e\wedge b$, where $a$ and $b$ do not involve $e$. With respect to this decomposition we have
\[
       \begin{pmatrix}Q'&g\\ f&Q'\end{pmatrix}.
\]
Here $f$ is the coefficient of $e$ in $l$ and $g$ is the value of the contraction on $e$. The other terms form $Q'$. In particular, $(Q')^2=fg$.

Suppose $f$ is a nonzero divisor. We can remove $e$ from the calculation by projecting to the second copy and taking coefficients modulo $f$. This is a surjective chain map to the smaller exterior algebra with differential $Q'$ modulo $f$. If $(a,fc)$ is a cycle in the kernel of the projection, we have
\[
      0=fa+Q'(fc)=f(a+Q'c).
\]
so $a=Q'c$. In particular, $(a,fc)=Q(c,0)$ is a boundary in the kernel. The projection therefore induces an isomorphism on homology.

When $g$ is a nonzero divisor we can use the same argument by interchanging $a$ and $b$. In this case we keep the first copy modulo $g$. Note that the projection to the first copy preserves the weight and that to the second copy drops the weight by one.

\smallskip
\noindent\emph{The linear relations.} Put $W=\im T_\sigma$. Let $b_1,\ldots,b_r$ be a basis of $W$ and complete it to a basis of $\F^n$. Write $l=L_1b_1+\cdots+L_rb_r$. Since $\rank T_\sigma=r$, we have $r$ independent linear forms $L_j$ in the variables $y_i$. We can thus make a linear change of variables over $\F$ in $\mc P$ taking $L_1,\ldots,L_r$ as the first $r$ variables. Now apply the projection to the second copy for $e=b_1,\ldots,b_r$ in turn. At the $j$-th step $f=L_j$ is a variable in $\mc P/(L_1,\ldots,L_{j-1})$, hence a nonzero divisor.

\smallskip
\noindent\emph{The quadratic relations.} We are left with an exterior algebra on $b_{r+1},\ldots,b_n$ over $B=\mc P/(l_1,\ldots,l_n)$. Since $l=0$ in $B$, the differential is contraction by the restriction of the linear form $e_i\mapsto x_i y_i=y_i^2+hy_i$.

We write the linear form in the basis $b_1,\ldots,b_n$. Put $t_j=b_j\cdot y$ for $1\le j\le n$. Since squaring fixes each entry of $b_j$, the value on $b_j$ is
\[
 b_j\cdot(y_1^2+hy_1,\ldots,y_n^2+hy_n)
    =(b_j\cdot y)^2+h(b_j\cdot y)=t_j^2+ht_j.
\]
Since $T_\sigma$ is symmetric, $l=0$ means that $y$ is orthogonal to $W$. In the new coordinates this just says $t_1=\cdots=t_r=0$, so $B=R[t_{r+1},\ldots,t_n]$.

For each $j>r$ we now use the projection to the first copy with $g=t_j^2+ht_j$. This polynomial is monic in $t_j$ and none of the preceding relations involve $t_j$. It follows that we can make all $n-r$ projections. At the end we have one copy of the quotient by the relations $t_j^2=ht_j$, with zero differential. Changing back to the $y_i$ gives the relations in Equation \ref{vert}.

The square-free monomials in $t_{r+1},\ldots,t_n$ give an $R$-basis. The generator $v_\sigma$ corresponding to $1$ has weight $r$, as we have projected to the second copy $r$ times. All the maps used above commute with multiplication by the $y_i$.
\end{proof}

\subsection{Circle labels and saddle maps}\label{circle-labels}

We give a description of the solutions to $T_\sigma y=0$. Start at the marked point with label zero and travel along the knot before smoothing. Add $y_i$ each time we pass through crossing $i$. When we return to the marked point the label is again zero, since each $y_i$ has been added twice.

\begin{figure}[htbp]
 \centering
 \includegraphics{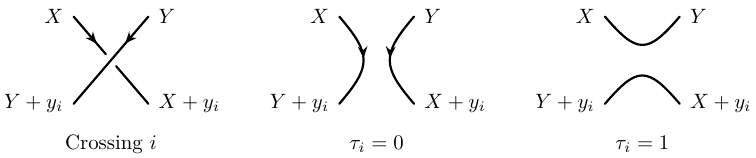}
\caption{The two visits to crossing $i$ and the two smoothings.}\label{fig:crossing}
\end{figure}

If the incoming labels at the two visits to $i$ are $X$ and $Y$ in that order, then
\[ Y=X+y_i+(Ay)_i .
\]
In fact, we add $y_i$ as we leave the crossing for the first time. A crossing $j$ different from $i$ contributes $y_j$ to the difference if we meet it exactly once between the two visits to $i$, i.e., if it is interlaced with $i$.

In Figure \ref{fig:crossing} we start at the upper left. The oriented smoothing gives $X=Y+y_i$, the other $X=Y$. Thus the labels agree on the smoothed arcs precisely when $(Ay)_i=\tau_i y_i$.

We conclude that $T_\sigma y=0$ if and only if the labels are constant on each circle of $\sigma$. Conversely, given labels on the circles with zero on the marked circle, we recover $y_i$ by taking the sum of the labels just before and just after a visit to $i$. This sum is the same at the two visits by the smoothing rule. Adding $y_i$ to the incoming label gives the outgoing label, so we recover the given labeling by following the knot from the marked point.

Over $\F$, the space of labelings is therefore $\ker T_\sigma$, of dimension $n-r$. This proves that $\sigma$ has $n-r+1$ circles. With the unmarked circle labels as coordinates, the module in Equation \ref{vert} has a variable $X$ satisfying $X^2=hX$ for each unmarked circle.

We use the quantum grading
\[ q=2n+\cubeht(\sigma)-2|\nu|-p .
\]
By Lemma \ref{vertical}, $p(v_\sigma)=r$. Thus the contribution of the circles to $q(v_\sigma)$ is $n-r$, one for each unmarked circle. The remaining shift is $n+\cubeht(\sigma)-2|\nu|$, as in Section \ref{reduction}. A dot lowers $q$ by two. We can now use $\varepsilon_q$ on $H(Q)$.

\begin{proposition}\label{firstpage}
Under the identification of Lemma \ref{vertical}, $(H(Q),D)$ is the reduced Bar-Natan complex $C_R$. The second and third pages are both $H(C_R)$, and $d_3$ has bidegree $(3,6)$.
\end{proposition}

\begin{proof}
Fix an edge at crossing $i$ and consider the two maps along this edge. Both are multiplication by $c_i$ on the polynomial rings. Let us take the direction in which two circles merge, say from $\sigma$ to $\sigma'$. If $\rank T_\sigma=r$, the count of circles above gives $\rank T_{\sigma'}=r+1$.

By Lemma \ref{vertical} the only element of weight $r+1$ at $\sigma'$ other than zero is $v_{\sigma'}$. Thus $c_iv_\sigma=\lambda v_{\sigma'}$ for some $\lambda\in\F$. We can determine $\lambda$ without choosing a representative for $v_\sigma$. Simply go back along the same edge. We get
\[
 c_i^2v_\sigma=(y_i+h)v_\sigma\ne0.
\]
The last element is nonzero since setting all the $y_j$ to zero in Equation \ref{vert} sends it to $h$ in $R$. Hence $\lambda=1$.

Identifying both generators with $1$, we see that the merge sends $1$ to $1$ and the split sends $1$ to $x_i$. All the $y_j$ commute with these maps, so this also determines the maps on the other monomials. In terms of the labels $X_1,X_2$ on the two circles at $\sigma$, we have
\[   x_i=y_i+h=X_1+X_2+h .
\]
This is the formula for the split. If the saddle meets the marked circle, we set the dot on that circle equal to zero in these formulas.

We have proved that $(H(Q),D)$ is the reduced complex $C_R$. Recall that $s_0-n$ is odd, where $s_0$ is the number of Seifert circles, since it is the Euler characteristic of a Seifert surface for a knot. Hence $1$ at $\nu$ has even quantum grading $s_0-1+n-2|\nu|$. At an adjacent vertex, both the height and the number of circles change parity. It follows that $q$ is always even.

Now $d_m$ raises the height by $m$. Since the total degree goes up by three, the weight $p$ changes by $3-2m$, i.e., $q$ changes by $m-(3-2m)=3m-3$. In particular, $d_2$ would change the quantum grading by three. Since the quantum grading is always even, we have $d_2=0$. The differential $d_3$ on $H(C_R)$ has bidegree $(3,6)$.
\end{proof}

Thus, for an edge $\sigma\to\sigma'$ of the cube at crossing $i$, the two saddle maps on $H(Q)$ are
\[
\begin{tikzcd}[column sep=5.8em]
 H(Q)_\sigma
   \arrow[r, shift left=0.65ex, "{(c_i\,E_i)_*}"]
 & H(Q)_{\sigma'}
   \arrow[l, shift left=0.65ex, "{(H_i)_*}"]
\end{tikzcd}
\]
The upper arrow is the edge map of $C_R$. The lower arrow, induced by $H_i=c_i\,F_i$, is the reverse saddle. It splits the circle just merged or merges the two circles just split. By (\ref{cube-homotopies}), this map is a chain homotopy from multiplication by $x_i$ to zero on $(H(Q),D)$. Thus $x_i$ acts by zero on $H(C_R)$. Compare \cite[Proposition 3.1]{SanoY}.

\begin{examplerevisited}{ex:trefoil}
The dot coordinates along the path in Figure \ref{trefoil-cube} are
\begin{equation}\label{trefoil-dots}
 \begin{array}{c|cccc}
  \sigma&000&100&110&111\\ \hline
  y&(U,U,U)&(0,0,0)&(X,X,0)&(X,X+Y,Y).
 \end{array}
\end{equation}
At $110$ we have $y_1=y_2$ and $y_3=0$ by Equation \ref{trefoil-matrix}. The last three splits to $111$ take the units to $y_i+h$ for $i=1,2,3$. Their sum is $h$ since $y_1+y_2+y_3=0$ at $111$. This gives the last arrow of Equation \ref{trefoil-complex}.
\end{examplerevisited}

\section{Conjugating the third differential}\label{operators}

Take $d=d_3$ as in Proposition \ref{firstpage}. Recall that in Example \ref{ex:trefoil} we needed $\mathcal{E} v=v+hu$. To get from $v$ to $hu$ we have to lower the height by three and $q$ by eight. Three reverse saddles account for the height and lower $q$ by six. We can get the remaining two by multiplying by some $x_i$.

\subsection{Three reverse saddles}
For an interlaced pair $e=\{i,j\}$, put
\[
 H_e=H_iH_j,\qquad T_e=[D,H_e]=x_iH_j+x_jH_i.
\]
Here we used \ref{cube-homotopies}. In particular $[D,T_e]=0$. Given two such pairs $e,f$, either $H_e T_f$ or $H_f T_e$ has commutator $T_eT_f$ with $D$. Choose a total order on the set of interlaced pairs to specify which one we take. Define
\begin{equation}\label{reverse-product}
                 E=\prod_{e<f}(1+H_eT_f).
\end{equation}
Each factor is its own inverse and the factors commute by \ref{cube-reverse}. The order just determines whether we use $H_eT_f$ or $H_fT_e$. By \ref{cube-homotopies}, $E$ commutes with $Q$. Compare \cite[Section 4.2.4]{SanoYK} for a related change of basis.

\begin{examplerevisited}{ex:trefoil}
All three pairs of crossings are interlaced. Using $H_i^2=0$ in Equation \ref{reverse-product}, we get
\begin{equation}\label{trefoil-reverse}
         E=1+(x_1+x_2+x_3)H_1H_2H_3.
\end{equation}
Let us apply $E-1$ to $v$. Following Figure \ref{trefoil-cube} from $111$ to $000$, we first merge twice and then split off an unmarked circle. At $000$, each $x_i$ acts by $U+h$ by Equation \ref{trefoil-dots}. We obtain
\begin{equation}\label{trefoil-path}
  1_{111}\longmapsto 1_{110}\longmapsto 1_{100}
  \longmapsto U+h \xrightarrow{\ \cdot(U+h)\ } (U+h)^2=hU .
\end{equation}
The first three arrows give $H_1H_2H_3$ and the last gives multiplication by $x_1+x_2+x_3$. Since the product of the three reverse saddles is zero away from $111$, we recover $\mathcal{E}$ in Equation \ref{trefoil-maps}.
\end{examplerevisited}

For an arbitrary knot there is one point to check even before we conjugate $d_3$. Although $E$ acts on $H(Q)$, it need not commute with $D$ on the polynomial rings. We need commutation on $H(Q)$ in order to get a map on $H(C_R)$. We will prove the following lemma.

\begin{lemma}\label{commlemma}
The map $E$ induces an $R$-linear automorphism $\mathcal{E}$ of $H(C_R)$. The difference $\mathcal{E}^{-1}d_3\mathcal{E}-d_3$ is induced by an $R$-linear chain map $\Omega$ on $(H(Q),D)$ which preserves each vertex and lowers $q$ by two. Moreover,
\begin{enumerate}[leftmargin=*,label=(\roman*)]
\item $[\Omega,H_i]=hH_i$ for each $i$.
\item On the oriented resolution, changing one crossing changes $\Omega$ by multiplication by $h$.
\end{enumerate}
\end{lemma}

We prove the lemma in Sections \ref{lifts} through \ref{end-comparison}. We first deduce Proposition \ref{operator} from it in the next subsection.

\subsection{The action on the cube}\label{product}
We first compare $\Omega$ with $h\varepsilon_q$. A reverse saddle $H_i$ changes the quantum grading by $-2$, so it interchanges the two congruence classes modulo four. Hence $[\varepsilon_q,H_i]=H_i$. In view of Lemma \ref{commlemma}(i), let
\[
                         B=\Omega+h\varepsilon_q
\]
Then $[B,H_i]=0$. We also have $[B,D]=0$ as $D$ preserves the quantum grading. It follows from \ref{cube-homotopies} that $B$ commutes with multiplication by all the $x_i$, or equivalently by all the $y_i$.

\begin{lemma}\label{common}
A single linear form in $h,y_1,\ldots,y_n$ gives the action of $B$ on every vertex.
\end{lemma}

\begin{proof}
Fix a resolution $\sigma$ and use the circle description of $H(Q)_\sigma$ in Section \ref{circle-labels}. Every circle label is a sum of $y_i$'s, so we know the map on the entire resolution once we know the image of $1$. In view of Equation \ref{vert}, the elements of quantum grading two less than that of $1$ are exactly the linear forms in $h,y_1,\ldots,y_n$. Write
\[
         B(1)=\gamma_\sigma h+\ell_\sigma(y),\qquad
         \gamma_\sigma\in\F,\quad \ell_\sigma\in K_\sigma^*,\quad
         K_\sigma=\ker T_\sigma .
\]
Here we regard $\ell_\sigma$ as a linear form on the kernel since the degree one relations on the $y_i$ are the entries of $T_\sigma y=0$.

Suppose $\sigma$ and $\sigma'$ differ only at $i$. Consider the saddle which is a merge between these vertices. On the labels a merge amounts to setting $y_i=0$. It takes $1$ to $1$. We may use the merge regardless of the direction of the edge, as $B$ commutes with both saddle maps. Comparing the images of $1$ in the two orders, we get
\[
 \gamma_\sigma=\gamma_{\sigma'},\qquad
 \ell_\sigma(u)=\ell_{\sigma'}(u)\quad\text{for } u\in K_\sigma\cap K_{\sigma'}.
\]
The intersection consists of the $u\in K_\sigma$ with $u_i=0$, since the two matrices differ in just the $i$-th diagonal entry. In particular all the $\gamma_\sigma$ agree.

Checkerboard color the diagram. Let $\sigma_b,\sigma_w$ be the two resolutions obtained by following the boundaries of the black and the white regions, respectively. Since $T_{\sigma_b}+T_{\sigma_w}=I$, the two kernels intersect trivially. There are $n+2$ regions by Euler's formula. Omitting the marked circle in each resolution, we get $\dim K_{\sigma_b}+\dim K_{\sigma_w}=n$. Hence
\[
                       \F^n=K_{\sigma_b}\oplus K_{\sigma_w} .
\]
Let $\ell$ be the linear form which agrees with $\ell_{\sigma_b}$ and $\ell_{\sigma_w}$ on these two subspaces. It suffices to check the following for an arbitrary $\sigma$ and $u\in K_\sigma$. We can write $u$ as the sum of two vectors such that for one of them we may go from $\sigma$ to $\sigma_b$ without changing the value of the linear form, and for the other we may go to $\sigma_w$.

Write $u=u_b+u_w$ as above. Put $T=T_{\sigma_b}$. On $K_{\sigma_b}$ this matrix is zero, while on $K_{\sigma_w}$ it acts as the identity since $T=I+T_{\sigma_w}$. We have
\[
             u_w=Tu=(T+T_\sigma)u=\diag(\sigma_b+\sigma)u.
\]
At the crossings where $\sigma$ differs from $\sigma_b$ we thus have $(u_w)_i=u_i$ and $(u_b)_i=0$. Starting at $\sigma_b$ with $u_b$ we may change precisely these crossings in any order. By the calculation for one edge, $u_b$ belongs to the kernel at every step and the value of the linear form on $u_b$ is unchanged. Similarly we can take $u_w$ from $\sigma_w$ to $\sigma$. Adding gives
\[
             \ell_\sigma(u)=\ell_{\sigma_b}(u_b)+\ell_{\sigma_w}(u_w)=\ell(u).
\]
\end{proof}

\begin{proof}[Proof of Proposition \ref{operator} assuming Lemma \ref{commlemma}]
On $H(C_R)$ each $x_i$ acts by zero by \ref{cube-homotopies}. We can therefore substitute $y_i=h$ in the linear form of Lemma \ref{common}. Denote the resulting scalar by $\kappa h$, $\kappa\in\F$. We show that $\kappa=0$.

We only need the value of $B$ on the oriented resolution for this calculation. In fact, the point $y_1=\cdots=y_n=h$ satisfies the relations there, as $T_\nu=A$ and $A\mathbf{1}=0$. The advantage of this resolution is that we can identify its circles before and after a crossing change. The quantum grading shifts by two up to sign. Therefore $h\varepsilon_q$ changes by multiplication by $h$. On the other hand Lemma \ref{commlemma}(ii) says exactly the same for $\Omega$. It follows that $B$ on this resolution, and hence $\kappa$, is independent of the crossing information.

Now make the diagram descending, by passing over a crossing the first time we meet it starting from the marked point. We get a diagram of the unknot. In particular $H(C_R)=R$ with generator in bidegree $(0,0)$. Since $d_3$ raises the homological grading by three, it is zero. By Lemma \ref{commlemma} the induced map of $\Omega$ is also zero. Applying $B$ to the generator we obtain $\kappa h=0$, which gives $\kappa=0$ as desired. This proves Equation \ref{identity}.
\end{proof}

\subsection{Comparing two lifts}\label{lifts}
We now start the proof of Lemma \ref{commlemma}. The first difficulty with $E$ is that the reverse saddles go down in the cube. In particular we cannot simply appeal to naturality of the spectral sequence. We recall how to compute $d_3$ on representatives. Take a $Q$-cycle $z_0$ whose class in $H(Q)$ is killed by $D$. We use the following equations.
\begin{equation}\label{obstruction}
 Qz_0=0,\qquad Dz_0=Qz_1,\qquad Dz_1=Qz_2,\qquad d_3[z_0]=[Dz_2].
\end{equation}
In this section we use even and odd for the quantum grading modulo two. By Proposition \ref{firstpage} we may start with $z_0$ even. The second equation is solvable since $Dz_0$ is a boundary with respect to $Q$, and we can take $z_1$ odd. Now $Dz_1$ is an odd $Q$-cycle, so it again represents zero in $H(Q)$. This gives $z_2$ even. Then $QDz_2=0$ and $D^2z_2=0$, so $Dz_2$ represents an element of $H(C_R)$.

To apply Equation \ref{obstruction} after a change of basis, we allow the $z_i$ to have components of different heights. Taking the components in three successive heights gives the usual calculation for each starting height. We check that the answer is independent of the choices. By linearity it suffices to consider $[z_0]=0$. Write $z_0=Du+Qv$ with $Qu=0$, taking $u$ even and $v$ odd. Since $z_1+Dv$ is an odd $Q$-cycle, there is some $w$ with $z_1+Dv=Qw$. We have
\[
 Q(z_2+Dw)=Dz_1+DQw=0,\qquad Dz_2=D(z_2+Dw).
\]
In other words, $Dz_2$ represents a boundary for the differential on $H(Q)$.

\begin{examplerevisited}{ex:trefoil}
We now recover $du=v$ in Equation \ref{trefoil-maps} by computing $d_3u$. Put $s_y=y_1+y_2+y_3$. We index a vertex of height one by the position $i$ of its nonzero bit. Take
\begin{equation}\label{trefoil-lift}
 z_0=s_y(s_y+c_1c_2+c_2c_3+c_3c_1),\qquad
 (z_1)_i=s_y+c_jc_k,\qquad z_2=1 ,
\end{equation}
Here $\{i,j,k\}=\{1,2,3\}$. For example, the equality $Dz_1=Qz_2$ at $110$ reads
\begin{equation}\label{trefoil-step}
    (Dz_1)_{110}=c_2(s_y+c_2c_3)+c_1(s_y+c_1c_3)=Q(1).
\end{equation}
We get the other two components by symmetry. The entries of $z_2$ are the constant polynomials $1$ on the three vertices of height two. We also have $Qz_0=0$, $Dz_0=Qz_1$ and $Dz_2=c_1+c_2+c_3$. At $000$ the factor $s_y+c_1c_2+c_2c_3+c_3c_1$ in $z_0$ is a $Q$-cycle of weight two. At $111$ the polynomial $Dz_2$ is a $Q$-cycle of weight one. They represent the units by Lemma \ref{vertical}, since both are nonzero and the weight of a nonzero $Q$-boundary is at least three. As $s_y$ acts by $U$ at $000$ by Equation \ref{trefoil-dots}, we get $d_3u=v$. Together with Equation \ref{trefoil-reverse} this recovers Equation \ref{trefoil-identity}.
\end{examplerevisited}

To keep track of the increase in cube height, introduce a formal variable $t$ of odd quantum grading. Working modulo $t^4$, we can write the first three equalities in Equation \ref{obstruction} together. Put
\[
 d_t=Q+tD,\qquad z=z_0+tz_1+t^2z_2+t^3z_3 .
\]
Then $d_tz=t^3r$ if and only if the first three equations hold and $r=Dz_2+Qz_3$. In particular $d_3[z_0]=[r]$. We call $z$ an even lift of $[z_0]$ when $z$ is even and $d_tz$ is divisible by $t^3$. The variable $t$ records the steps of the calculation and we take $H(C_R)$ over the original ring $R$ throughout.

Suppose that $E$ induces $\mathcal{E}$ on $H(C_R)$. We look for an even $R[t]/(t^4)$-linear automorphism $G$ and an operator $\Omega$ on the polynomial complex commuting with $Q$ and $D$ such that
\begin{equation}\label{conjugation}
                  G\equiv E\pmod t,\qquad G^{-1}d_tG=d_t+t^3\Omega .
\end{equation}
Now take an even lift $z$ of $[z_0]$. Multiplying Equation \ref{conjugation} on the left by $G$ and applying both sides to $z$, we get
\[
 d_t(Gz)=t^3E(r+\Omega z_0).
\]
Here the constant term of $Gz$ is $Ez_0$. Hence $Gz$ is an even lift of $\mathcal{E}[z_0]$. We conclude that
\[
                    \mathcal{E}^{-1}d_3\mathcal{E}[z_0]=d_3[z_0]+[\Omega z_0].
\]
This gives the required comparison on $H(C_R)$. We point out that a term $t^3[Q,N]$ on the right in Equation \ref{conjugation} makes no difference in homology, since $[Q,N]z_0=QNz_0$. We will in fact remove this term by changing the coefficient of $t^3$ in $G$.

We use the following two operators on the endomorphisms of the polynomial complex.
\[
 \eta(f)=[Q,f],\qquad \delta(f)=[D,f].
\]
We have $\eta^2=\delta^2=\eta\delta+\delta\eta=0$ by \ref{cube-differentials}. Recall that for $e=\{i,j\}$ we put $H_e=H_iH_j$ and $T_e=\delta(H_e)$. In particular, $\eta(H_e)=\eta(T_e)=0$. We claim that
\begin{equation}\label{productrule}
           E^{-1}d_tE=d_t+tS,\qquad S=\sum_{e<f}T_eT_f .
\end{equation}
Apply the product rule to Equation \ref{reverse-product}. When $\delta$ is applied to $1+H_eT_f$, we get $T_eT_f$. Multiplying this by $1+H_eT_f$ still gives $T_eT_f$, as $T_f^2=0$. Thus this factor contributes $T_eT_f$ to $E^{-1}\delta(E)$ and we get Equation \ref{productrule} since $E$ commutes with $Q$.

We must now change basis so as to remove $tS$ without introducing a term in $t^2$. We do this in two steps.

\subsection{The first correction}\label{cube-homotopy-proof}
We first look for a homotopy between $S$ and zero with respect to $Q$. Fix $i<j$ and consider the coefficient of $H_iH_j$ in the product rule above. The sum of the coefficients of $H_i$ over the $T_e$ containing $H_i$ is $\theta_i$, and similarly for $H_j$. In the product $\theta_i\theta_j$ we can choose the same pair for $i$ and for $j$ only if the pair is $\{i,j\}$. This choice contributes $x_i x_j$ and has to be excluded when $A_{ij}=1$. Recall that $H_i^2=0$. We obtain
\[
         S=\sum_{i<j}(\theta_i\theta_j+A_{ij}x_ix_j)H_iH_j .
\]

We want to write $S=[Q,L]$. Recall that $H_i=c_iF_i$. We have two ways of obtaining a multiple of $H_i$ as a commutator with $Q$. Put $Z_i=F_i\omega_i$. Then
\[
             \eta(Z_i)=\theta_iH_i,\qquad \eta(F_i)=y_iH_i .
\]
For $\eta(F_i)$ only the term $c_i y_i\omega_i$ in $Q$ contributes, as the change from $\sigma_i=1$ to $\sigma_i=0$ adds one to $\omega_i$. On the other hand $[Q,\omega_i]=c_i(\theta_i+y_i\omega_i)$. Multiplying this on the left by $F_i$ and adding $y_iH_i\omega_i$ proves the formula for $\eta(Z_i)$. In order to use the formula for $\eta(F_i)$ on $x_ix_jH_iH_j$, write $x_ix_j=y_ix_j+h y_j$. We thus obtain $\eta(L)=S$ for
\begin{equation}\label{WLM}
        L=\sum_{i<j}Z_i\theta_jH_j+
              \sum_{i<j}A_{ij}(F_ix_jH_j+hH_iF_j).
\end{equation}
At this point $E$ already gives an automorphism on $H(C_R)$. In fact, Equation \ref{productrule} gives $[D,E]=ES$. Since $E$ commutes with $Q$ we have $ES=[Q,EL]$, so the map induced by $E$ on $H(Q)$ commutes with its differential. We denote the resulting automorphism on homology by $\mathcal{E}$.

We next use $L$ to remove the coefficient of $t$ in Equation \ref{productrule}. We could conjugate by $1+tL$, but it is easier to keep track of the terms of orders two and three if we write $L$ as a sum and conjugate one factor at a time. Collecting the terms involving $Z_i$ or $F_i$ in Equation \ref{WLM}, we get $L=\sum_i L_i$ with
\[
 L_i=F_i(\omega_iU_i+V_i),\qquad
 U_i=\sum_{j>i}\theta_jH_j,\qquad
 V_i=\sum_{j>i}A_{ij}x_jH_j+h\sum_{j<i}A_{ij}H_j .
\]
Fix $i$. By \ref{cube-homotopies} and \ref{cube-reverse}, $U_i$ and $V_i$ commute with one another and with $Q$, and we have $U_i^2=V_i^2=0$. They involve no change at crossing $i$. The operator $L_i$, on the other hand, always lowers the $i$-th bit when it is nonzero. In particular, $L_i^2=0$. Inserting $Q$ between the two copies of $L_i$ does not change the $i$-th coordinate, so $L_iQL_i=0$ as well. We have
\begin{equation}\label{one-crossing}
 (1+tL_i)d_t(1+tL_i)
       =d_t+t\eta(L_i)+t^2\delta(L_i)+t^3 L_iDL_i .
\end{equation}

In $L_iDL_i$, the middle map must raise the $i$-th bit again. Only $c_iE_i$ can do this. It commutes with $\omega_i$, whereas $\omega_i F_i=F_i(\omega_i+1)$. Thus
\[
 L_iDL_i=H_i\big((\omega_i+1)U_i+V_i\big)(\omega_iU_i+V_i)=H_iU_iV_i .
\]
We need the right hand side to be a commutator with $Q$. Putting $N_i=H_i(\sum_{j>i} Z_j)V_i$, we have
\[
 \eta(N_i)=H_i\Big(\sum_{j>i}\theta_jH_j\Big)V_i=H_iU_iV_i
\]
by the formula for $\eta(Z_j)$ and $\eta(H_i)=\eta(V_i)=0$.

We now compose the changes of basis $1+tL_i$ in increasing order of $i$. For $j\ne i$ we claim that $L_j$ commutes with both $\eta(L_i)$ and $\delta(L_i)$. For the former this follows from $\eta(L_i)=H_i(\theta_iU_i+y_iV_i)$. For the latter, expand
\[
 \delta(L_i)=c_i\omega_i U_i+Z_i\delta(U_i)+c_iV_i+F_i\delta(V_i).
\]
The four operators $U_i,V_i,\delta(U_i),\delta(V_i)$ are sums of multiples of reverse saddles or of the identity, since $\delta(H_k)=x_k$. Each commutes with $L_j$. Also $L_j$ involves the $i$-th crossing only through $x_i$ and $H_i$. Both commute with $F_i,Z_i,c_i$ and $c_i\omega_i$. For example, $\omega_i$ commutes with $H_i$ since $H_i$ changes both the bit and the parity of the exponent of $c_i$. This proves the claim.

Finally $S$ commutes with all the $L_i$ and the cubic terms are unchanged modulo $t^4$. Putting $W=\prod_{i=1}^n(1+tL_i)$ and $N=\sum_iN_i$, we can add up the contributions in Equation \ref{one-crossing}. The linear terms cancel $tS$ in Equation \ref{productrule} since $\eta(L)=S$. We get
\begin{equation}\label{first-change}
       (EW)^{-1}d_t(EW)=d_t+t^2\delta(L)+t^3[Q,N].
\end{equation}

\subsection{The second correction}\label{end-comparison}
Recall that we work modulo $t^4$. Hence $1+t^2M+t^3N$ is its own inverse, and
\[
 (1+t^2M+t^3N)d_t(1+t^2M+t^3N)
   =d_t+t^2\eta(M)+t^3\big(\delta(M)+\eta(N)\big).
\]
This change of basis does not affect the other two terms on the right of Equation \ref{first-change}. In particular the two copies of $t^3[Q,N]$ cancel. Our task is now to find $M$ such that $\eta(M)=\delta(L)$. Once we have such an $M$, putting $G=EW(1+t^2M+t^3N)$ will give
\begin{equation}\label{last-change}
 G^{-1}d_tG=d_t+t^3\Omega,\qquad \Omega=\delta(M).
\end{equation}

\smallskip
\noindent\emph{Terms involving two crossings.} Let $R_i=\delta(Z_i)$. We have $R_i=c_i\omega_i$ and $\eta(R_i)=\delta\eta(Z_i)=\theta_i x_i$. Recall that the first summand of $L$ for $i<j$ is $Z_i\theta_jH_j$. Applying $\delta$ to $Z_i$ gives a term $R_i\theta_jH_j$, and we have $\theta_jH_j=\eta(Z_j)$. With this in mind, put
\[
 M_0=\sum_{i<j} R_iZ_j+\sum_{i<j} A_{ij}c_iF_j.
\]
We first compare $\eta(M_0)$ with $\delta(L)$. For the terms in the first sums of $L$ and $M_0$ we have
\[
 \begin{aligned}
 \delta(Z_i\theta_jH_j)&=R_i\theta_jH_j+Z_i\theta_jx_j,\\
 \eta(R_iZ_j)&=x_i\theta_i Z_j+R_i\theta_jH_j.
 \end{aligned}
\]
Upon adding and summing over $i<j$, we are left with $\sum_i x_i\theta_i Z_i$, since $\sum_{j\ne i}x_j\theta_j=x_i\theta_i$.

Now assume the two crossings are interlaced. The second sums in $L$ and $M_0$ give, by $\delta(F_i)=c_i$ and $\eta(c_i)=x_i y_i$,
\[
 \begin{aligned}
 \delta(F_ix_jH_j+hH_iF_j)&=c_ix_jH_j+x_j^2F_i+h x_i F_j+hH_ic_j,\\
 \eta(c_iF_j)&=x_iy_iF_j+c_iy_jH_j.
 \end{aligned}
\]
The sum of the right hand sides is $x_j^2F_i+x_i^2F_j+h(c_iH_j+c_jH_i)$. Summing over the interlaced pairs gives the coefficient $\sum_j A_{ij}x_j^2=\theta_i^2$ of $F_i$. With $(Ac)_i=\sum_j A_{ij}c_j$, we have proved
\begin{equation}\label{single-crossing-error}
       \delta(L)+\eta(M_0)
        =\sum_i\bigl(x_i\theta_i Z_i+\theta_i^2 F_i+h(Ac)_iH_i\bigr).
\end{equation}

\smallskip
\noindent\emph{The terms at a single crossing.} For the coefficient of $F_i$ in Equation \ref{single-crossing-error}, recall that $p_i$ differentiates with respect to $c_i$. In particular $[p_i,x_j]=0$ for every $j$. Writing $c_i\omega_i=x_ip_i+\tau_i c_i$, we get $[Q,p_i]=\theta_i+\tau_i y_i$. Hence
\[
      \eta(F_i p_i)=\theta_i F_i+y_i Z_i
\]
Multiplying by $\theta_i$ gives the correct coefficient of $F_i$ and gives $y_i\theta_i$ in place of $x_i\theta_i$ for $Z_i$. We have thus reduced the right hand side of Equation \ref{single-crossing-error} to
\[
 h\sum_i\bigl(\theta_i Z_i+(Ac)_iH_i\bigr).
\]
Both terms suggest taking $[P_i,c_i]=Z_i$ for an operator $P_i$ involving the $i$-th crossing only. In fact this would give
\[
 [P_i,x_i]=Z_ic_i+c_iZ_i=H_i,\qquad
 [P_i,\theta_j]=A_{ij}H_i
\]
so that $[P_i,\sum_jc_j\theta_j]=\theta_iZ_i+(Ac)_iH_i$.

We now construct $P_i$. On a monomial at $\sigma$, let $m$ denote the exponent of $c_i$. Recall that $\omega_i$ acts by $m+\sigma_i+\nu_i$ modulo two. We use the integer $k_i=m+2-\sigma_i-\nu_i$ and reduce modulo two only after taking the binomial coefficient. The reason for keeping an integer here is that we want a coefficient whose difference at two consecutive values of $m$ gives the above parity. We have
\[
 \binom{k_i+1}{2}-\binom{k_i}{2}=k_i.
\]
Also $c_iE_i$ increases $m$ and $\sigma_i$ simultaneously, so it leaves $k_i$ unchanged. We use
\[
              P_i(c_i^m)=\binom{k_i}{2}F_i(c_i^{m-1})\quad(m>0),
              \qquad P_i(1)=0
\]
We extend $P_i$ by linearity over $R$ and over the polynomial variables other than $c_i$. Note that if $\sigma_i=1$ and $m=0$, then $k_i=1-\nu_i$ and $\binom{k_i}{2}=0$. If $\sigma_i=0$ the factor $F_i$ gives zero anyway. Thus the above calculation is valid also at $m=0$ and we obtain
\[
                [P_i,c_i]=Z_i,\qquad [P_i,x_i]=[Z_i,c_i]=H_i .
\]
The operator $P_i$ preserves $k_i$ since it lowers $m$ and $\sigma_i$ together. It commutes with every $\omega_j$, including $\omega_i$. From $\omega_i^2=\omega_i$ and $c_iH_i=x_iF_i$ we get
\[
\begin{aligned}
 \eta(P_i)
   &= Z_i(\theta_i+y_i\omega_i)+(Ac)_iH_i+c_iH_i\omega_i\\
   &= (\theta_i+h)Z_i+(Ac)_iH_i .
\end{aligned}
\]
Note that we only need this equality after multiplying by $h$. In particular $h^2 Z_i=0$ and hence $\eta(M)=\delta(L)$ for the following $M$.
\[
                  M=M_0+\sum_i(\theta_i F_i p_i+hP_i).
\]
This finishes the construction of $G$. We record that $L_i,M,N$ have quantum gradings $-5,-2,-7$, respectively, so $G$ is even. Moreover $G\bmod t=E$ and
\[
 \delta(\Omega)=\delta^2(M)=0,\qquad
 \eta(\Omega)=\delta\eta(M)=\delta^2(L)=0.
\]
We can therefore apply Equation \ref{last-change} as in Section \ref{lifts} to conclude that $\Omega$ induces $\mathcal{E}^{-1}d_3\mathcal{E}-d_3$.

\smallskip
\noindent\emph{The two properties of $\Omega$.}
We are left with the two assertions of Lemma \ref{commlemma}. First of all, $\delta$ takes $R_iZ_j$ to $R_iR_j$ and $c_iF_j$ to $c_ic_j$. For every other summand in $M$, $\delta$ just changes back the bit lowered by the summand. In particular $\Omega$ preserves each vertex. It lowers $q$ by two since $D$ preserves $q$.

For a monomial $f=c_1^{m_1}\cdots c_n^{m_n}$ at the vertex $\sigma$, put $k_i=m_i+2-\sigma_i-\nu_i$. Writing out the terms of $\delta(M)$, we get
\[
 \Omega f=\sum_{i<j}(R_iR_j+A_{ij}c_ic_j)f
          +\sum_i\left(\theta_i(c_ip_i+F_iE_i)+h\binom{k_i}{2}\right)f.
\]
We will check the second sum when we consider the effect of a crossing change.

Now $[M,H_i]=0$. For the part involving $R_i$ we have already checked this in Section \ref{cube-homotopy-proof}. For the other terms the only possible issue is at $i$ itself, where both compositions of two lowering maps are zero. We have $[M,x_i]=hH_i$ since $p_i$ commutes with $x_i$ and $[P_i,x_i]=H_i$. Using the product rule for $\delta$ on $[M,H_i]$ we get
\[
                  [\Omega,H_i]=[M,x_i]=hH_i .
\]

For the last assertion of Lemma \ref{commlemma}, take $\sigma=\nu$. On this resolution $\omega_i=c_ip_i$ for every $i$. In particular the expressions for $\delta(R_iZ_j)$ and $\delta(c_iF_j)$ do not involve the crossing signs. We are left with the following two calculations.
\[
             \delta(F_i p_i)=c_i p_i+F_iE_i,\qquad
             \delta(P_i)(c_i^m)=\binom{k_i}{2}c_i^m .
\]
The first one follows from $p_ic_i+c_ip_i=1$. For the second one, recall that $D$ contributes only $c_iE_i$. On one face of the cube we have to apply $c_iE_i$ before $P_i$, and on the other face we apply it after $P_i$. Since $c_iE_i$ preserves $k_i$ when it is nonzero, the answer in both cases is $\binom{k_i}{2}$ times the monomial we started with.

At the oriented resolution $F_iE_i$ is the identity for a positive crossing and zero for a negative crossing. Also $k_i=m+2$ in the first case and $k_i=m$ in the second. As
\[
 \binom{m+2}{2}-\binom{m}{2}=2m+1,
\]
a crossing change changes each of the two maps above by the identity. The coefficients of these maps in $\Omega$ are $\theta_i$ and $h$, respectively. The first coefficient acts trivially on the homology of $Q$ at this resolution, since $\theta_i=(Ay)_i$ and $T_\nu=A$ in Equation \ref{vert}. We are left with multiplication by $h$, proving the lemma. \qed

\begingroup
\enlargethispage{\baselineskip}
\raggedright
\bibliographystyle{alpha}
\bibliography{references}

@misc{Bal20,
  author = {Ballinger, William},
  title = {{Concordance invariants from the $E(-1)$ spectral sequence on Khovanov homology}},
  howpublished = {arXiv:2004.10807v1},
  year = {2020},
  eprint = {2004.10807v1},
  archiveprefix = {arXiv},
  url = {https://arxiv.org/abs/2004.10807v1}
}

@book{BKR26,
  editor = {Baykur, R. {\.I}nan{\c{c}} and Kirby, Robion C. and Ruberman, Daniel},
  title = {{{K3}: A new problem list in low-dimensional topology}},
  series = {Mathematical Surveys and Monographs},
  volume = {295},
  publisher = {American Mathematical Society},
  year = {2026},
  doi = {10.1090/surv/295},
  url = {https://doi.org/10.1090/surv/295}
}

@article{BN05,
  author = {Bar-Natan, Dror},
  title = {{Khovanov's homology for tangles and cobordisms}},
  journal = {Geom. Topol.},
  volume = {9},
  pages = {1443--1499},
  year = {2005},
  doi = {10.2140/gt.2005.9.1443},
  eprint = {math/0410495},
  archiveprefix = {arXiv},
  url = {https://doi.org/10.2140/gt.2005.9.1443}
}

@misc{Cheng26,
  author = {Cheng, Zhechi},
  title = {{Khovanov and knot Floer homology of fibered positive links}},
  howpublished = {arXiv:2610.16539v2},
  year = {2026},
  eprint = {2610.16539v2},
  archiveprefix = {arXiv},
  primaryclass = {math.GT},
  url = {https://arxiv.org/abs/2610.16539v2}
}

@article{DLS26,
  author = {Dunfield, Nathan M. and Lipshitz, Robert and Sch{\"u}tz, Dirk},
  title = {{Local equivalence and refinements of Rasmussen's $s$-invariant}},
  journal = {J. Topol.},
  volume = {19},
  number = {1},
  pages = {e70056},
  year = {2026},
  doi = {10.1112/topo.70056},
  eprint = {2312.09114v3},
  archiveprefix = {arXiv},
  url = {https://doi.org/10.1112/topo.70056}
}

@article{GW25,
  author = {Gujral, Onkar Singh and Wang, Joshua},
  title = {{A minimality property for knots without Khovanov $2$-torsion}},
  journal = {Algebr. Geom. Topol.},
  volume = {25},
  number = {7},
  pages = {4073--4075},
  year = {2025},
  doi = {10.2140/agt.2025.25.4073},
  eprint = {2310.06163},
  archiveprefix = {arXiv},
  url = {https://doi.org/10.2140/agt.2025.25.4073}
}

@article{ILM25,
  author = {Iltgen, Damian and Lewark, Lukas and Marino, Laura},
  title = {{Khovanov homology and rational unknotting}},
  journal = {Quantum Topol.},
  volume = {16},
  number = {4},
  pages = {655--741},
  year = {2025},
  doi = {10.4171/QT/244},
  eprint = {2110.15107},
  archiveprefix = {arXiv},
  url = {https://doi.org/10.4171/QT/244}
}

@article{K00,
  author = {Khovanov, Mikhail},
  title = {{A categorification of the Jones polynomial}},
  journal = {Duke Math. J.},
  volume = {101},
  number = {3},
  pages = {359--426},
  year = {2000}
}

@article{K03,
  author = {Khovanov, Mikhail},
  title = {{Patterns in knot cohomology I}},
  journal = {Experiment. Math.},
  volume = {12},
  number = {3},
  pages = {365--374},
  year = {2003},
  eprint = {math/0201306},
  archiveprefix = {arXiv},
  primaryclass = {math.QA},
  url = {https://arxiv.org/abs/math/0201306}
}

@article{KMunknot,
  author = {Kronheimer, P. B. and Mrowka, T. S.},
  title = {{Khovanov homology is an unknot-detector}},
  journal = {Publ. Math. Inst. Hautes \'{E}tudes Sci.},
  volume = {113},
  pages = {97--208},
  year = {2011},
  doi = {10.1007/s10240-010-0030-y},
  eprint = {1005.4346},
  archiveprefix = {arXiv},
  url = {https://doi.org/10.1007/s10240-010-0030-y}
}

@misc{KWZ19,
  author = {Kotelskiy, Artem and Watson, Liam and Zibrowius, Claudius},
  title = {Immersed curves in {Khovanov} homology},
  howpublished = {arXiv:1910.14584},
  year = {2019},
  eprint = {1910.14584},
  archiveprefix = {arXiv},
  url = {https://arxiv.org/abs/1910.14584}
}

@misc{Nahm25b,
  author = {Nahm, Gheehyun},
  title = {{Spectral sequences in unoriented link Floer homology}},
  howpublished = {arXiv:2505.01914v1},
  year = {2025},
  eprint = {2505.01914v1},
  archiveprefix = {arXiv},
  url = {https://arxiv.org/abs/2505.01914v1}
}

@article{OSgenus,
  author = {Ozsv{\'{a}}th, Peter and Szab{\'{o}}, Zolt{\'{a}}n},
  title = {{Holomorphic disks and genus bounds}},
  journal = {Geom. Topol.},
  volume = {8},
  pages = {311--334},
  year = {2004},
  url = {https://msp.org/gt/2004/8-1/gt-v8-n1-p08-s.pdf}
}

@article{OSknot,
  author = {Ozsv{\'a}th, Peter and Szab{\'o}, Zolt{\'a}n},
  title = {{Holomorphic disks and knot invariants}},
  journal = {Adv. Math.},
  volume = {186},
  number = {1},
  pages = {58--116},
  year = {2004},
  doi = {10.1016/j.aim.2003.05.001},
  eprint = {math/0209056},
  archiveprefix = {arXiv},
  url = {https://doi.org/10.1016/j.aim.2003.05.001},
  issn = {0001-8708},
  mrnumber = {2065507},
  mrclass = {57M27 (57R58)}
}

@article{PS14,
  author = {Przytycki, J{\'o}zef H. and Sazdanovi{\'c}, Radmila},
  title = {{Torsion in Khovanov homology of semi-adequate links}},
  journal = {Fund. Math.},
  volume = {225},
  pages = {277--303},
  year = {2014},
  doi = {10.4064/fm225-1-13},
  eprint = {1210.5254},
  archiveprefix = {arXiv},
  url = {https://doi.org/10.4064/fm225-1-13}
}

@misc{SanoY,
  author = {Sano, Taketo},
  title = {{A $y$-ification of Khovanov homology}},
  howpublished = {arXiv:2602.17435v2},
  year = {2026},
  eprint = {2602.17435v2},
  archiveprefix = {arXiv},
  url = {https://arxiv.org/abs/2602.17435v2}
}

@misc{SanoYK,
  author = {Sano, Taketo},
  title = {{$y$}-ified {Khovanov} homology, {Koszul} duality, and knot concordance},
  howpublished = {arXiv:2612.02249},
  year = {2026},
  eprint = {2612.02249},
  archiveprefix = {arXiv},
  url = {https://arxiv.org/abs/2612.02249}
}

@article{Shu14,
  author = {Shumakovitch, Alexander N.},
  title = {{Torsion of Khovanov homology}},
  journal = {Fund. Math.},
  volume = {225},
  number = {1},
  pages = {343--364},
  year = {2014},
  doi = {10.4064/fm225-1-16},
  eprint = {math/0405474},
  archiveprefix = {arXiv},
  url = {https://doi.org/10.4064/fm225-1-16}
}

@article{Shu21,
  author = {Shumakovitch, Alexander N.},
  title = {Torsion in {Khovanov} homology of homologically thin knots},
  journal = {J. Knot Theory Ramifications},
  volume = {30},
  number = {14},
  pages = {Paper No. 2141015, 17},
  year = {2021},
  doi = {10.1142/S0218216521410157},
  eprint = {1806.05168},
  archiveprefix = {arXiv},
  url = {https://doi.org/10.1142/S0218216521410157}
}

@article{Turner06,
  author = {Turner, Paul R.},
  title = {{Calculating Bar-Natan's characteristic two Khovanov homology}},
  journal = {J. Knot Theory Ramifications},
  volume = {15},
  number = {10},
  pages = {1335--1356},
  year = {2006},
  doi = {10.1142/S0218216506005111},
  eprint = {math/0411225},
  archiveprefix = {arXiv},
  url = {https://doi.org/10.1142/S0218216506005111}
}

@misc{WangTop,
  author = {Wang, Jiajun},
  title = {{On the top and next-to-top terms of knot Floer homology}},
  howpublished = {arXiv:2612.31249v1},
  year = {2026},
  eprint = {2612.31249v1},
  archiveprefix = {arXiv},
  url = {https://arxiv.org/abs/2612.31249v1}
}
\endgroup
\end{document}